\documentclass[a4paper, 10pt, notitlepage]{article}
\usepackage[utf8]{inputenc}
\usepackage{graphicx}
\usepackage{subcaption}
\usepackage{color}
\usepackage{url}
\usepackage{geometry}

\usepackage{caption, tabularx}
\usepackage{enumitem, ragged2e}
\usepackage[svgnames]{xcolor}

\usepackage[small]{titlesec} 
\usepackage{amssymb}
\usepackage{amsfonts}
\usepackage{amsthm}
\usepackage{empheq,amsmath}
\usepackage{gensymb}
\usepackage[switch]{lineno} 

\usepackage[symbol]{footmisc}

\numberwithin{equation}{section} 

\renewcommand{\thefootnote}{\arabic{footnote}}

\theoremstyle{remark}

\renewenvironment{abstract}
{\begin{quote}
\noindent \rule{\linewidth}{.5pt}\par{\bfseries \abstractname.}}
{\medskip\noindent \rule{\linewidth}{.5pt}
\end{quote}
}

\usepackage{booktabs}
\usepackage{array}
\usepackage[numbers,sort&compress]{natbib}
\newcommand{\Supp}[1]{Supplementary Section~S#1}
\newcolumntype{L}[1]{>{\RaggedRight\arraybackslash}p{#1}}
\newcolumntype{Y}{>{\RaggedRight\arraybackslash}X}

\begin{document}
\begin{center}
\large{\textbf{DESIGNING AND CONTINUOUSLY DEVELOPING A POSTGRADUATE MODULE IN MATHEMATICAL AND COMPUTATIONAL MODELLING: STUDENT-CENTRED PRACTICE THROUGH THE COVID-19 PANDEMIC}}\\
\end{center}

\begin{center}
F. DE MELO VIR\'ISSIMO$^{1,2,4,}${\renewcommand{\thefootnote}{\fnsymbol{footnote}}\footnote[1]{Corresponding Author. e-mail: f.de-melo-virissimo@lse.ac.uk.}}, T. AMBRIZZI$^{2,3}$, L. M. MOSSO DUTRA$^{2,3}$\\
\end{center}

\begin{center}
{\small \it $^1$National Oceanography Centre, European Way, Southampton, SO14 3ZH, United Kingdom}\\
{\small \it $^2$Interdisciplinary Climate Investigation Center, Universidade de S\~ao Paulo\\
Rua do Mat\~ao, 1226, Cidade Universit\'aria, 05508-090, S\~ao Paulo, SP, Brazil}\\
{\small \it $^3$Instituto de Astronomia, Geofísica e Ciências Atmosféricas, Universidade de S\~ao Paulo\\
Rua do Mat\~ao, 1226, Cidade Universit\'aria, 05508-090, S\~ao Paulo, SP, Brazil}\\
{\small \it $^4$Grantham Research Institute on Climate Change and the Environment, London School of Economics and Political Science, London, WC2A 2AE, United Kingdom}\\
\end{center}

\begin{center}
     \textbf{NOTE: THIS IS A NON-PEER REVIEWED PREPRINT}
\end{center}

{\small
\begin{abstract}
We reflect on the design and continuous development of a cross-disciplinary postgraduate module in mathematical and computational modelling over its first three editions (2020–2022). Originally conceived for in-person delivery, the module was redesigned for online teaching during the Covid-19 pandemic and subsequently evolved from an intensive two-week course into a semester-long module. Throughout this process, a student-centred approach, initially grounded in our own teaching and research experience, was progressively refined through student feedback and later interpreted in the light of educational research. 
Drawing on this experience and on perspectives from student-centred, active and research-based learning, we identify five transferable design principles: start from the students and keep listening; learn modelling by doing research; make the mathematics visible and paced; open up the community; and choose the delivery mode for access. We illustrate these principles using enrolment and completion records, student feedback and research outputs, while acknowledging the limitations of the available evidence. 
Our experience suggests that postgraduate modelling education can benefit from integrating authentic research activities, flexible delivery and opportunities for collaboration beyond institutional boundaries. In particular, online teaching can enable forms of cross-institutional interaction and research collaboration that complement, rather than merely substitute for, in-person learning.
\\
\end{abstract}

\begin{center}
\end{center}

\begin{center}
\end{center}
}

\newpage

\sloppy

\section{Introduction}
\label{Sec1}

Mathematical and computational modelling plays an essential role in higher education (HE). It is not only a feature of Mathematics degrees, but also of cross-discipline settings across STEM and beyond, where students are required to use mathematical ideas, concepts and methodologies to formulate and solve problems about real systems and data. Although modelling is widespread at undergraduate level, it becomes omnipresent at postgraduate-research (PGR) level, in physics and engineering, and beyond, in the environmental, economic and even social sciences. At this level, modelling is also a tool that many students need for their own research, and taught modules, which are an important and well established part of PhD training around the world\footnote{In the United States, new PhD students usually undertake one to three years of classes before progressing into the research component. In public universities in Brazil, taught modules are a compulsory part of Masters and PhD degrees (see \Supp{1}). In other countries, such as the UK, although not entirely compulsory, such a taught element is also present. Examples in the context of Mathematics are the Taught Course Centre (TCC, \url{https://www.maths.ox.ac.uk/groups/tcc}) and the Mathematics Access Grid Instruction and Collaboration (MAGIC, \url{https://maths-magic.ac.uk/}) consortium, which offer semester-long modules on advanced topics in pure and applied mathematics to UK-based postgraduate students.}, are a natural place to learn it. In this paper, we use \emph{mathematical modelling} to mean the process of translating a question about a real system into mathematical terms, analysing or solving the resulting problem, and interpreting and testing the results against observations---what \citet{dunn2019:modellingframework} describe as ``mathematising the context''. By \emph{computational modelling} we mean modelling approaches in which computation plays a central role, whether through data analysis, model construction and calibration, numerical solution of mathematical equations, or simulation, ranging from algebraic or simple low-dimensional systems of ordinary differential equations (ODEs) to complex models requiring high-performance computing.

Teaching modelling at PGR level is, however, not straightforward. The students in a single class may range from applied mathematicians, to oceanographers, to atmospheric scientists, each with different mathematical and domain backgrounds. This poses a natural challenge to the design of any such module: how to accommodate this diversity of prior knowledge and learning needs within one class? The difficulty is not only one of technique, but also of judgement: students need to learn how to turn a question into equations, what to keep and what to leave out, and what the solution says about the original question. This can be seen as a \textit{threshold concept}, that is, one that transforms the way students think about a subject once it is grasped, but that is often troublesome to reach~\citep{meyer2003:threshold}.

The existing literature addresses parts of this problem. Studies on teaching with modelling have looked, for example, at high school and college students~\citep{sokolowski2015:mathmodelling} and at an engineering degree~\citep{florensa2016:mathmodelling}. At postgraduate level, some studies concern students in education, either learning statistics through \textit{problem-based learning}~\citep{tarmizi2010:pbl,tarmizi2012:pbl} or using digital tools to learn mathematics~\citep{naidoo2020:pgmaths}. Accounts of modelling courses for PGR students from different disciplines also exist, but we found only a few. \citet{saito2013:interdisciplinary} report on a graduate course on interdisciplinary modelling for water and climate, offered several times since 2005, with a focus on its organisation and on how students evaluated it. \citet{cortez2023:stochastic} describe one edition of a course on stochastic processes in biology, taught online in 2020 to mathematicians and biologists. We did not find an account that follows a PGR modelling module from one edition to the next, includes how the mathematics itself is taught, and reflects on this development in the light of the education literature. This is one of the two gaps to which we aim to contribute with this manuscript.

Specifically, this manuscript describes our practitioner's experience of designing and teaching a mathematical and computational modelling module in a cross-discipline setting, at PGR level, and of its multi-year development over three editions (2020--2022) at the University of S\~ao Paulo (USP) in Southeast Brazil. There were several challenges along the way: a cohort with mixed backgrounds, too little time to explore a complex subject, derivations that ran too fast, to mention a few. 
But the largest of them was the Covid-19 pandemic, which forced us to re-design the module for distance learning before it had been taught for the first time. Many of the innovations that resulted from the pandemic are already well documented, such as in the special issue of \emph{Teaching Mathematics and its Applications}~\citep{gillard2021:specialissueINTROCOVID}, but mostly in the context of school- and undergraduate-level education. At master's level, \citet{li2023:graduatecovid} compared student performance in Spring 2019 and Spring 2020 in a mathematics programme in the United States that already taught on-campus and distance students together in live online lectures, concluding that the impact of the pandemic could be minimal provided that the right delivery method, in their case synchronous teaching, was in place. However, much less has been reported about teaching mathematical modelling at PGR level during the pandemic or after it. This is the second gap to which we aim to contribute (Sections~\ref{Sec3.3} and~\ref{Sec5.1}). 

Here, we write as reflective practitioners. Additionally, our account rests on module records, an anonymous student survey, the students' research outputs, and our own notes and recollections. Since there is no comparison group, what we offer is a reflection supported by this evidence.
We also read this multiyear development through the lens of \textit{communities of practice}. In this view, students learn by taking part in the work of a community, at first in small ways, and gradually become full members of it~\citep{lave1991:situated}. Such a community shares a domain and a practice, and learns through the interactions of its members~\citep[see][]{li2009:cop}. For PGR students, this is the research community of their field(s), and modelling is part of its practice. This theoretical lens, as such, was not part of the original design (Section~\ref{Sec2}), and only came later, as we became more familiar with the education literature, and helped us to make sense of choices we had already made.

For colleagues who design and/or teach a similar module today, this paper offers three contributions. The first is an account of what changed from one edition to the next, and why (Section~\ref{Sec3} and Table~\ref{table1}). The second is a set of five design principles, each with its rationale, the evidence we have for it, and its caveats (Section~\ref{Sec4} and Table~\ref{table2}). The third is a description of how the teaching of the mathematics itself changed, from derivations shown on slides to derivations written live with the students (Section~\ref{Sec4.3}). Although most attention is given to
mathematics teaching up to first-degree level, many of the issues discussed here---mixed backgrounds, modelling as a new way of thinking, and project-based assessment---are shared with advanced undergraduate-level modelling modules; indeed, advanced undergraduate students also attended our classes as non-enrolled students.

The paper is organised as follows. Section~\ref{Sec2} describes our approach, the evidence we use and the pedagogical ideas we use to reflect on our practice. Section~\ref{Sec3} presents the module, its initial design and its development over three design cycles. Section~\ref{Sec4} presents the five design principles that emerged from this development. Section~\ref{Sec5} discusses the role of the pandemic, interprets the module as a community of practice, states the limits of our evidence and reflects on the gap between evidence and teaching practice, and Section~\ref{Sec6} concludes. Contextual and detailed material is provided in the Supplementary Materials.

\section{Approach}
\label{Sec2}

This is a practitioner's case study of one module across three editions, written by its lecturer (the first author), its co-responsible academic (the second author) and the administrator who supported it (the third author). We approach it as reflective practitioners~\citep[p.~61]{schon1983:reflective}: the module was developed in iterative cycles of planning, teaching, gathering feedback and revising, which resemble the iterative cycles of design-based research~\citep{dbrc2003:dbr}, although the module was not set up as a research study. We treat each module edition as one design cycle, and organise the changes made in each cycle by: 1) the different aspects of the module (see Table~\ref{table1}); and by 2) the components of the module framework (see Figure~\ref{fig1}).

Our evidence comes from four sources: (i) module records, namely enrolment, attendance, completion and the projects submitted; (ii) an anonymous survey run halfway through the module in 2020, and repeated in later editions, whose questions are given in \Supp{2}; (iii) the students' research outputs, such as theses, articles and talks; and (iv) the lecturers' own notes and recollections. Survey results are reported only in aggregate form, and no individual responses are quoted. 

Our initial design choices were based on our empirical experience as lecturers (and, earlier, as students) rather than on the education literature. Several of these choices turned out to match well-established pedagogical ideas, which we use as lenses throughout: student-centred learning~\citep{oneill2005:scl,wright2011:scl,trinidad2020:scl} and self-directed learning~\citep{brookfield2009:sdl,robinson2020:sdl}; active learning~\citep{bonwell1991:active,freeman2014:active}; the role of teacher talk~\citep{planas2023:mathstalk}; threshold concepts~\citep{meyer2003:threshold}; problem-based learning~\citep{rezio2022:pbl}; and communities of practice~\citep{lave1991:situated}. We introduce each where it is used in the text, rather than in a separate review. 

We therefore present our conclusions as evidence-informed reflections, without claiming to establish causal relationships or to rigorously demonstrate the effectiveness of specific teaching practices. The limitations of this approach are discussed in Section~\ref{Sec5.3}.

\section{The module and its development}
\label{Sec3}

\subsection{Context}
\label{Sec3.1}

The module, \emph{Mathematical and Computational Modelling of Marine Biogeochemical Cycles} (unit code AGM5840), was offered by the University of S\~ao Paulo's (USP) Interdisciplinary Climate Investigation Center (INCLINE), through the Postgraduate Program of the Institute of Astronomy, Geophysics and Atmospheric Sciences (IAG); the institutional context is described in \Supp{1}. It was originally conceived as a short, intensive and research-oriented module on mathematical and computational modelling applied to marine biogeochemical cycles, with a focus on the marine carbon cycle, to be delivered in person in the second half of August 2020.

Such condensed modules are a common feature of the postgraduate programmes offered at USP. They are optional\footnote{Although such modules are optional, the taught element itself is a compulsory part of Masters and PhD degrees at USP (see \Supp{1}). There are similar arrangements elsewhere: in the UK, for example, some mathematics PhD programmes integrate a Master of Research (MRes) year, such as the UKRI Centre for Doctoral Training in Statistics and Applied Mathematics at Bath (SAMBa, \url{https://samba.ac.uk/}), which requires first-year PhD students to take a number of classes over the first two semesters.}, tend to cover recent and/or specific research topics or areas that are new to the department offering them, and are often taught by visiting lecturers from Brazil and abroad. Their offer is therefore largely opportunistic: a module is typically taught when a suitable lecturer happens to be visiting, and its content follows that lecturer's expertise. In the present case, the novelty brought is the foundational bridge between applied and computational mathematics and marine biogeochemistry.

Marine biogeochemistry is, as the name suggests, a multidisciplinary field that studies the influence of biology, chemistry and geology (and physics) in the cycling of chemical elements in the oceans, such as organic and inorganic forms of carbon. A module on its mathematical and computational modelling therefore involves a number of different disciplines and tends to attract students with a range of backgrounds. This is the challenge described in Section~\ref{Sec1}: how to cater for everyone? Or even, how to deliver some technical, multidisciplinary content in a way that is understandable and useful to each individual in such a diverse cohort?

\subsection{Initial design (2019--2020)}
\label{Sec3.2}

The planning for this module started in late 2019 and concluded in February 2020, as any new module must be approved by both the hosting department and the hosting postgraduate program. The module was intended to be offered to postgraduate (both Masters and PhD) students at USP's main campus in S\~ao Paulo city, from 17th until 28th August 2020. A total of 30 places were available: 20 to regular postgraduate students at USP and 10 to postgraduate students external to the university (e.g. visitors and those enrolled at other institutions). Despite being a mathematical and computational modelling class in essence, given its cross-disciplinary appeal the module was also offered to students from ocean sciences (biological, chemical, geological, physical), atmospheric sciences, geophysics, biology, ecology and other related subjects, in addition to mathematical sciences students. All classes were to be taught in Portuguese only, which is the case with most postgraduate modules offered at USP. In this condensed format, all content was to be taught within a short time: daily lectures of 2 hours each over two weeks, with a total of 20 hours of lectures, plus an estimated 10 hours of off-class activities, including the final project.

\begin{figure}[!t]
  \centering
\includegraphics[width=0.95\textwidth]{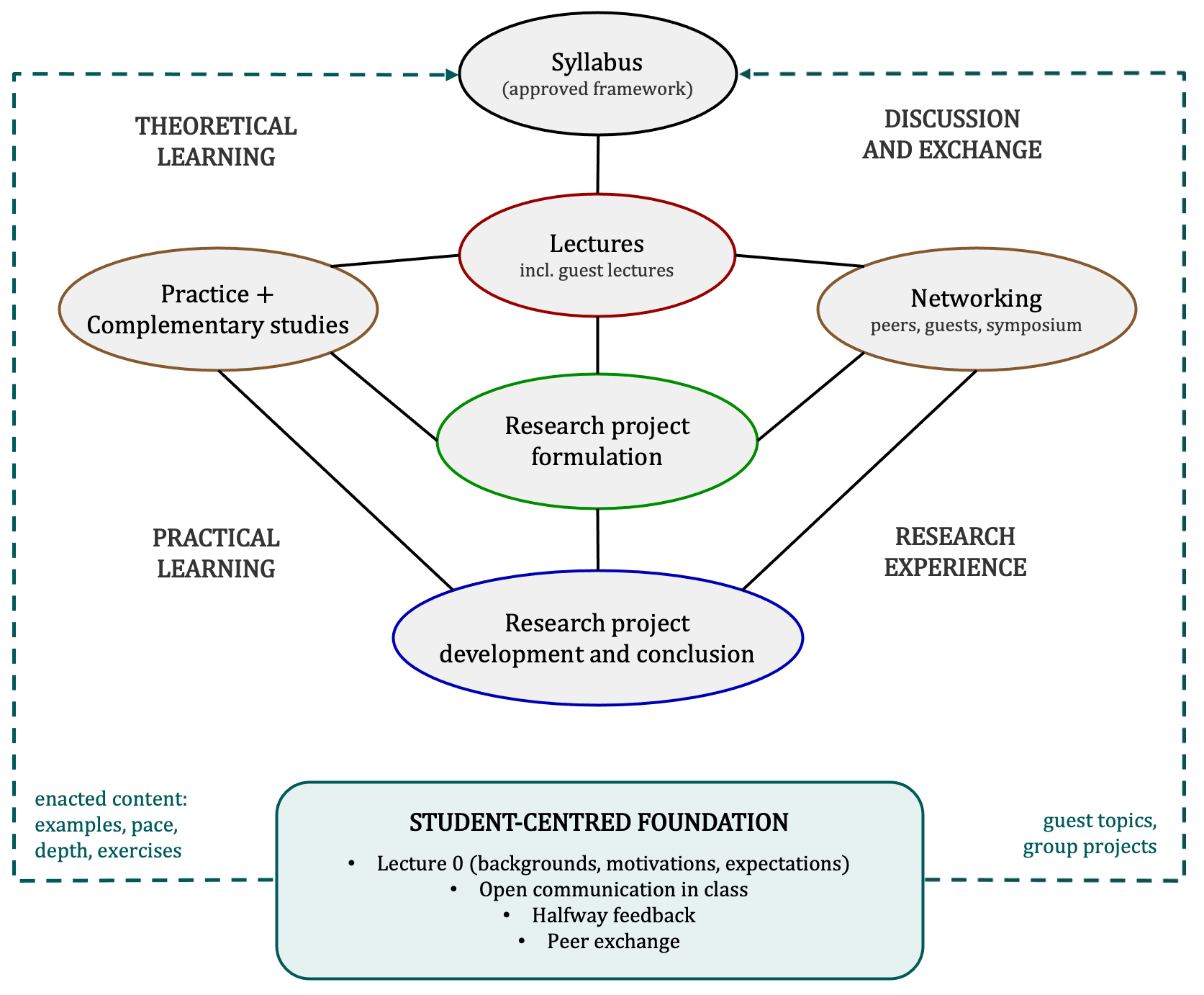}
\caption{Framework of the module. Four pillars (theoretical learning, practical learning, discussion and exchange, research experience) are supported by six actions (ellipses), linked where they depend on each other. All rest on a student-centred foundation (lecture 0, open communication in class, feedback halfway through the module, peer exchange), through which students shaped the content actually taught and the choice of guest topics, within the approved syllabus.}
\label{fig1}
\end{figure}

The framework conceived for the module is presented in Fig.~\ref{fig1}. It had four pillars---theoretical learning (TL), practical learning (PL), discussion and exchange (DE), and research experience (RE)---supported by six interdependent actions. Underpinning them all was a \textit{student-centred foundation} 
based on the first author's previous teaching experience: an opening session (listed as ``lecture 0'' in the lecture plan) in which students introduce themselves, their backgrounds, motivations and research interests, and discuss what they expect from the module; open communication during classes, so that students could interrupt, ask and suggest at any time; and a feedback survey halfway through the module.

Here it is useful to distinguish the \emph{approved syllabus} from the \emph{enacted content}. The syllabus---the module's name, aims, broad topics and assessment---must be fixed for a module to be approved, and it was. The content actually taught---examples, pace, depth and exercises---was not, and it changed in response to the students throughout the module's development (Table~\ref{table1}); from 2020, once guest lectures had been introduced with the move online, the students' interests also shaped which guest lecturers were invited to cover which topics (see Section~\ref{Sec4.4}).

The syllabus was a cross-discipline one, with two aims in mind: first, to cover very basic aspects, including basic terminology and theory, of marine biogeochemical cycles, with a focus on the carbon cycle; second, to introduce key elements of mathematical and computational modelling, from simple low-dimensional ``box models'' to the use and modification of complex computational models in a high-performance computing setting. In terms of prerequisites, the module was designed to require only the minimum of mathematics and numerical computing necessary to understand the modelling techniques. At USP, this level of mathematical education is usually equivalent to 3--4 semesters of a generic undergraduate degree in STEM\footnote{Science, Technology, Engineering, and Mathematics.}. Although not essential, we highlighted that a good understanding of ODEs, linear algebra and scientific programming (e.g. in MATLAB\footnote{MATrix LABoratory (MATLAB), a proprietary programming language and software environment for numerical and scientific computing. See \url{https://uk.mathworks.com/products/matlab.html}.} or Python\footnote{Python, a general-purpose, high-level programming language with an extensive ecosystem of open-source libraries for numerical and scientific computing. See \url{https://www.python.org}.}) would give students a better experience. No knowledge of marine biogeochemistry was required, as the basic elements would be introduced throughout the module. This self-contained approach made it more accessible to students from other disciplines, particularly from the mathematical (non-physical) sciences. Given the diversity of academic backgrounds expected in the classroom, the content was split in two: the first week would cover the basic topics at a normal pace, leaving the advanced, intensive content for the second week.

There were no exams planned for this module. Instead, students were to be assessed through a small research project, proposed and carried out by each student on a topic of their choice related to the module. The coursework was divided in two parts: a short abstract (maximum 300 words), due before the last scheduled lecture and worth 10\% of the final grade, and the project itself, due one month later and worth the remaining 90\% (further details in \Supp{3}). Finally, content was to be delivered through lectures on the blackboard, with occasional use of screen-projected slides, and supported by reading materials (papers, book chapters, audiovisuals) made available on USP's Moodle\footnote{Moodle (Modular Object-Oriented Dynamic Learning Environment), an open-source learning management system (LMS) widely used worldwide to deliver and manage online courses and learning activities.} portal, \emph{e-Disciplinas}\footnote{Web: \url{https://edisciplinas.usp.br/}}. Given the intensive schedule, no exercise sheets were planned, as there would not be enough time between classes for such practice.

\subsection{Cycle 1 (2020): re-design for online delivery}
\label{Sec3.3}

When Covid-19 was officially declared a pandemic by the World Health Organization (WHO) on 11th March 2020~\citep{cucinotta2020:covid}, traditional education at all levels had to be stopped and an alternative had to be put in practice in a short time, without any previous trials and thorough planning. In mathematical HE, as in HE in general, we witnessed an immediate migration to distance learning, supported by already existing platforms, software and tools such as Moodle, Panopto\footnote{Panopto, a proprietary video platform used for recording, hosting and sharing educational content. See \url{https://www.panopto.com}.} and electronic lecture notes, as well as some emerging ones such as the videoconferencing software Zoom\footnote{Zoom, a proprietary video-conferencing platform used for live online teaching, virtual seminars, group discussions and collaborative learning. See \url{https://www.zoom.com}.}~\citep{nifhloinn2021:softwareCOVID} and, in some cases, expertise from well established distance-learning institutions such as the UK's Open University\footnote{The Open University (OU) is a UK public research university internationally recognised for its pioneering role in open, flexible and distance learning in higher education. See \url{https://www.open.ac.uk}.}~\citep{hilliam2021:openuniCOVID}.

As the Covid-19 pandemic hit S\~ao Paulo in March 2020, all in-person classes at USP were suspended on 17th March until further notice\footnote{See the official statement (in Portuguese): \url{https://jornal.usp.br/?p=307493}.}. Teaching at undergraduate and postgraduate levels had to continue remotely. This was an abrupt change for an institution without much experience in distance learning, so adaptation was needed at all levels. It was no exception for this module, which had to be completely re-developed while keeping the same syllabus and schedule.

For this module, all lectures and meetings moved to Zoom. In the absence of a writing board, slides were produced for all lectures from scratch, which was the most substantial change, and made available after each lecture; to supplement the lectures, open-access (online) materials were prioritised, as library access was restricted during lockdown. To foster interaction, the students created a WhatsApp\footnote{WhatsApp, a proprietary messaging application supporting real-time text, voice and video communication, including group conversations and file sharing. See \url{https://www.whatsapp.com}.} group to communicate with each other without the presence of the lecturer. The use of a writing pad was planned, so that the lecturer could write on the slides, for example when explaining a mathematical derivation, but it only arrived on 22nd August, after the end of the first week. Two guest lectures were added (Section~\ref{Sec4.4}), and the module was opened to postgraduate students from any Brazilian institution\footnote{In Brazil, students who meet the relevant enrolment requirements may enrol in individual postgraduate-level modules (\textit{disciplinas isoladas}) at public universities free of charge, without necessarily being enrolled in a full degree programme. Eligibility is open to Brazilian and Portuguese nationals, as well as foreign nationals holding Brazilian residency status, and generally extended to nationals of member states of the Community of Portuguese Language Countries (CPLP), subject to applicable agreements and institutional regulations.}. Group projects, which the lecturer had considered from the start, were announced after the halfway survey, in which students asked for them (Section~\ref{Sec4.4}). Further details of these arrangements are given in \Supp{3}.

From the 30 places available, 25 students enrolled, and the remaining 5 places were opened to students who asked to attend as non-enrolled students (\emph{ouvintes}), either because they could not commit to the workload or because they could not enrol in time. Among the enrolled students, there were 15 USP postgraduate students (7 Masters, 8 PhD), mostly from the Mathematics and Oceanography programmes; 2 postdoctoral researchers; and 6 students from other universities (3 Masters, 3 PhD) in Southeast and South of Brazil, and 1 Masters degree-holder working in a relevant industry sector, and one PhD student based in Norway. Their backgrounds went well beyond mathematics, including atmospheric chemistry, environment and water resources, coastal ecology, animal biology and benthic ecology, and coastal biodiversity. Three students cancelled their registration in the first week; of the others, all but one attended at least 90\% of the lectures.

Twenty enrolled students completed the coursework, 14 individually and 6 in pairs; the two postdoctoral researchers were exempt from assessment, and one non-enrolled student also chose to complete a project, giving 21 students and 18 projects. The anonymous survey, run at the end of the first week (halfway through the course), was answered by 23 students: 19 rated the first week as good or very good and 4 as regular, and 17 found the pace adequate (the full results are given in \Supp{2}). The module was followed by the \emph{I Early Career Symposium on Marine Biogeochemical Modelling}, an international event held online on 13th--14th January 2021 (see Section~\ref{Sec4.4} and \Supp{4}).

Delivering the module was demanding. Despite the benefits of the online format---slides, for instance, were easier to recycle and reuse---lecturer and students were all adapting to it, and the pace of the lectures was testing for both. Having all classes compressed into two weeks of screen time made it more exhausting than normal, particularly for the lecturer, as it was in addition to the time spent preparing slides and other materials.

\subsection{Cycle 2 (2021): from condensed unit to semester-long module}
\label{Sec3.4}

Following the first edition, the module was re-offered in 2021, keeping the online format (see Section~\ref{Sec4.5}). As in 2020, all 30 places were filled: in addition to Masters and PhD students from IAG-USP and IO-USP, the module attracted a further 15 postgraduate students from other Brazilian institutions covering the South, Southeast and Northeast regions, as well as an independent student and some non-enrolled students. In line with the 2020 students' feedback, 
it went from being a condensed unit to a semester-long postgraduate module with 4 credits (60 activity hours): lectures were spread over 6 weeks, with three 2-hour lectures a week, followed by time for the students to complete, submit and present their projects. The number of lectures thus increased from 10 to 18, allowing a more in-depth coverage of the content.

Many other changes were made for 2021, several of them based on the 2020 feedback (Table~\ref{table1}). Screenshots from on-screen derivations and explanations were taken and made available after each class; exercise sheets and extra materials, including computational ones, were added; and in-class exercises were introduced, in which students worked in groups in breakout rooms for 5 minutes on a question relevant to the lecture. Five of the 18 lectures were given by guest lecturers on specialised topics, such as modelling in palaeoceanography~\citep{wilson2018:paleo,odalen2020:paleo}, Lagrangian particle tracking~\citep{vansebille2018:lagrangian} and the Brazilian Earth System Model~\citep{veiga2019:besm}, as set out in a weekly lecture plan shared with the students. The longer format also gave more room to topics from the lecturer's own research~\citep{dmv2022:seasonality,dmv2024:seasonality} (combining the methods taught with more advanced domain knowledge) to be presented in class, showing students how the models taught in the module are used in current research. Through a collaboration with colleagues from the University of Bristol (UK) and the GEOMAR Helmholtz Centre for Ocean Research Kiel (Germany), some students developed their projects with the Earth system model cGENIE\footnote{cGENIE: the carbon-centric version of GENIE, the Grid ENabled Integrated Earth system model. See \url{https://www.seao2.info/mymuffin.html}.}~\citep{ridgwell2007:cgenie}, under the co-supervision of an expert. Written project guidelines were provided for the first time, to make the aims of the project and what was expected clearer to the students. To develop research skills further, project reports had to be written as a research article in (high impact) letter format, following the author guidelines of the American Geophysical Union's \emph{Geophysical Research Letters}\footnote{See \url{https://grl-submit.agu.org/cgi-bin/main.plex?form\_type=display\_auth\_instructions} (last access: 29th Dec 2026).}. Finally, a two-day seminar was organised for the students to present their projects to each other, with some selected for the \emph{II Early Career Symposium on Marine Biogeochemical Modelling}, held online on 7th--8th December 2021 (\Supp{4}).

\subsection{Cycle 3 (2022): consolidation}
\label{Sec3.5}

In 2022, the module ran as a consolidated, semester-long postgraduate module, with only punctual changes from 2021: the approved syllabus, the weekly structure of 18 lectures from late August to early October, the assessment and the project guidelines remained essentially the same. Additionally, at the students' request from 2021, post-class summary videos (10--15 minutes long) were recorded and made available after each class. Enrolment was similar to that of previous years: 26 of the 30 places were filled, again including 15 postgraduate students from other Brazilian institutions, as well as students from Portugal and Mozambique, and some non-enrolled students. The changes were minor: the examples of global models in the syllabus were updated to include, for example, PISCES\footnote{PISCES: Pelagic Interactions Scheme for Carbon and Ecosystem Studies. See \url{https://www.pisces-community.org}.}, CROCO\footnote{CROCO: Coastal and Regional Ocean COmmunity model. See \url{https://www.croco-ocean.org}.} and cGENIE, together with the Coupled Model Intercomparison Project (CMIP), and a lecture on biogeochemical modelling in CMIP6~\citep{eyring2016:CMIP6} was added to the lecture plan; two textbooks were added to the core literature; and the project guidelines gained an explicit statement on academic integrity. The project timeline followed that of 2021, with an abstract at the end of September, the final project in early November and a two-day seminar in mid-November. The \emph{III Early Career Symposium on Marine Biogeochemical Modelling} was held online on 15th February 2023, reduced to a single day\footnote{In response to a growing online event fatigue and the return to hybrid and in-person working, we condensed the event into a single day to maintain audience engagement and minimise the time commitment required of attendees.}, with four keynote talks and four student talks; at the students' request, their talks were recorded and made available on the streaming platform YouTube for the first time, as the keynote talks had always been (\Supp{4}). All five group projects in 2022 brought together students from different institutions; one of them, for example, joined three students, one from USP and two from other institutions---the kind of cross-institution collaboration that the online format had been expected to enable from the start (Section~\ref{Sec4.4}). 

Table~\ref{table1} summarises the development of the module over the three cycles, aspect by aspect, including how the mathematics was taught.

\begin{table}[!t]
\centering
\footnotesize
\setlength{\tabcolsep}{3pt}
\renewcommand{\arraystretch}{1.15}
\caption{Development of the module over three design cycles. P1--P5 refer to the design principles of Section~\ref{Sec4}; letters in square brackets refer to the components of the framework in Fig.~\ref{fig1}: the pillars theoretical learning [TL], practical learning [PL], discussion and exchange [DE] and research experience [RE], and the student-centred foundation [F].}
\label{table1}
\begin{tabularx}{\textwidth}{L{22mm} Y Y Y Y}
\toprule
Aspect & Initial plan (2019--20) & Cycle 1: re-design (2020) & Cycle 2: extension (2021) & Cycle 3: consolidation (2022) \\
\midrule
Format & In person; 2 weeks; 10 daily 2-h lectures & Online (Zoom); same schedule & Online; semester-long: 6 teaching weeks, 18 lectures, then project time & As 2021 \\
Audience [DE] & USP students and visitors & Postgraduates from any Brazilian institution; non-enrolled students & As 2020; 15 external students; 30 of 30 places filled & As 2021, plus students based abroad; 26 of 30 places filled \\
Language [DE] & Portuguese only & Portuguese lectures; English slides and one guest lecture & As 2020, plus more guest lectures and materials in English & As 2021 \\
Student input (P1) [F] & Lecture 0; open communication; halfway survey & As planned; survey led to group projects, pad, more time & Lecture 0; survey; changes from 2020 feedback & As 2021; symposium talks recorded at students' request \\
Mathematical content and derivations (P3) [TL] & First principles, box models to complex models; derivations on the blackboard & Derivations on slides (too fast); then live on a writing pad, on blank slides & As 2020; more depth; exercise sheets; post-class screenshots from derivations & As 2021, with post-class summary videos \\
Practice (P3) [PL] & Reading only & Reading; textbook exercises suggested & Exercise sheets; computational materials; 5-min breakout exercises & As 2021 \\
Project and assessment (P2) [RE] & Individual project; abstract 10\%, report 90\% & Individual or group project & Written guidelines; letter-format report; external co-supervision (cGENIE); 3 group projects (1 across institutions) & As 2021; academic-integrity statement; 5 group projects (all across institutions) \\
Community (P4) [DE, RE] & Lecturer; office hours; e-mail & Two guest lectures; students' WhatsApp group; symposium (Jan 2021) & Five guest lectures; Slack; breakout rooms; seminar; II Symposium & Guest lectures; seminar; cross-institution group projects; III Symposium (Feb 2023, one day) \\
Delivery decision (P5) & In person by default & Online by necessity & Online by choice, for access & Online by choice \\
\bottomrule
\end{tabularx}
\end{table}

\section{Five design principles}
\label{Sec4}


When we designed the module, we did not start from the education literature, but from our own experience as lecturers and, earlier, as students. The intention, however, was student-centred from the beginning: we wanted to know who our students were, what they needed and what they expected from the module, and to adapt our teaching accordingly. Over the three cycles, the students' feedback, the constraints of the pandemic and our own reflection turned these initial choices into a more consistent way of teaching.

Looking back, and reading our practice against the literature, we identify five principles (P1 to P5) that guided this development.
For each, we give its rationale in the literature, what we did across the three cycles, the evidence available, and what may transfer to other settings. This information is also summarised in Table~\ref{table2}.

\begin{table}[!t]
\centering
\footnotesize
\setlength{\tabcolsep}{3pt}
\renewcommand{\arraystretch}{1.15}
\caption{Summary of the five design principles (Sections~\ref{Sec4.1}--\ref{Sec4.5}). The last column gives suggestions for colleagues, offered from a single case and subject to the caveats discussed in each section and in Section~\ref{Sec5.3}.}
\label{table2}
\begin{tabularx}{\textwidth}{L{20mm} Y Y Y Y}
\toprule
Principle & Rationale (literature) & What we did & Evidence & Suggestions and caveats \\
\midrule
P1: Start from the students, and keep listening & Student-centred and self-directed learning; inclusive curriculum & Lecture 0 on students' backgrounds and aims; open communication in class; halfway feedback; enacted content adapted within the approved syllabus & 2020 survey (aggregate); changes in Cycle 2 traced to students' requests (Table~\ref{table1}) & Ask early and halfway, and act on it visibly; the approved syllabus constrains topics, not examples, pace or guests \\
P2: Learn modelling by doing research & Problem-based learning; self-directed learning & Open-topic research project; abstract then project; research-letter format and seminar from 2021 & 18 projects in 2020; thesis chapters, publications, symposium talks & Suits PGR students with their own research; outputs also reflect students' abilities and environments \\
P3: Make the mathematics visible and paced & Threshold concepts; teacher talk; active learning & Live derivations on a blank slide; exercises and breakout tasks from 2021; summary videos from 2022 & Survey requests for slower derivations; peer help with computing & Slow down and derive with students; support modelling, ODEs and programming explicitly \\
P4: Open up the community & Communities of practice; legitimate peripheral participation & Needs-based guest lectures; cohort from many institutions; group work; symposia; chat for questions & Well-attended guest lectures; low group uptake in 2020, cross-institution groups later; symposium talks & Offer group work early and give it time; institutional rules on guests may apply; offer a written channel for questions \\
P5: Choose the delivery mode for access & Digital practices in student-centred higher education; blended learning & Stayed online after 2020, by choice, for access and collaboration & About a third of the 2020 cohort from other institutions & Decide from who the module is for; online loses informal contact \\
\bottomrule
\end{tabularx}
\end{table}

\subsection{P1: Start from the students, and keep listening}
\label{Sec4.1}

\emph{Rationale.} Student-centred learning (SCL) is a widely used but loosely defined term: \citet{oneill2005:scl} note that it can mean different things to different people, and that many who claim to practise it do not. 
Using the five areas identified by \citet{weimer2002:learner}, \citet{wright2011:scl} describes it in terms of the balance of power in the classroom, the function of the content, the roles of teacher and student, the responsibility for learning, and the purpose and processes of evaluation.
In a study involving 93 university students and faculty members across humanities, sciences, engineering and management, \citet{trinidad2020:scl} compared these five areas with their views and found that both groups readily associate engagement and skills-building with SCL, but rarely question assessment and teacher--student power relations, which are some of SCL's more foundational aspects. These two less visible areas are relevant here, as our students chose their own project topics and helped to shape the content taught.
A related idea is self-directed learning (SDL), in which students take responsibility for their own learning. In a survey of 497 undergraduate and postgraduate students in China during the 2020 lockdown, \citet{sun2023:sdl} found that SDL was associated with greater engagement in online learning through the value that students placed on knowing the learning goals. This suggests that making the goals explicit and meaningful matters, particularly online.

\emph{What we did.} Each edition opened with lecture 0. After introducing himself, the module, its aims, timeline and assessment, the lecturer asked each student about their background, what they study, their research interests and motivation, and what they expected to get out of the module; these questions were asked orally, and students could comment again, in writing, in the open questions of the survey halfway through the module. Communication was kept open during classes: students could interrupt, ask questions by voice or in the chat box on Zoom, and make suggestions at any time. Within the approved syllabus, students' stated interests shaped the enacted content, such as the examples used, the pace and depth of topics and, from 2021, which external lecturers were invited to cover which specialised topics (Section~\ref{Sec4.4}). Students also had power over their assessment in three important aspects: they chose their own project topic, the approach used, and whether to work alone or in a group.

\emph{Evidence.} The 2020 survey was run halfway through the module, at the end of the first week, so that its results could benefit the same cohort and not only the next one. Its open answers shaped the second week, confirming the need to derive the equations live on the writing pad, and led to the announcement of group projects; they also led to the main changes of Cycle 2, including the longer module format, exercise sheets and screenshots from on-scree derivations (Table~\ref{table1}). The survey also gives some evidence that the design accommodated a diverse cohort: 19 of the 23 respondents agreed that the module was organised to allow all students to participate, 3 were neutral and 1 disagreed. The split of content into a basic and an advanced week, the self-contained treatment of the biogeochemistry and the free choice of project were our responses to the challenge of mixed backgrounds. They are in the spirit of an inclusive curriculum, that is, one designed to ``minimise the barriers that students may face in accessing the curriculum'' (Gravestock, 2011, as cited in \citealp[p.~7]{robinson2012:scmaths}).

\emph{What transfers, and caveats.} A small PGR cohort makes this kind of listening much easier than in large classes, where \citet{oneill2005:scl} note that SCL can be harder to justify in terms of resources.
Asking for feedback halfway through, rather than only at the end, means that students can benefit from their own suggestions while the module is still running.
However, our approach also had limits. While students influenced the content, the pace and their project topics, the assessment criteria and the grading remained the lecturers' responsibility. This is in line with \citet{trinidad2020:scl}, who found that assessment is one of the aspects of SCL that teachers and students question least.

\subsection{P2: Learn modelling by doing research}
\label{Sec4.2}

\emph{Rationale.} Problem-based learning (PBL) organises learning around open problems rather than content coverage. 
Its use in HE mathematics has already been investigated, with encouraging results. \citet{rezio2022:pbl} used PBL to teach applied mathematics to engineering students in Portugal, in online classes during the pandemic, and reported that students integrated previous and new knowledge and developed personal and teamwork skills. In Malaysia, \citet{tarmizi2012:pbl} found that postgraduate students taught statistics through PBL performed better overall than a conventionally taught group.
SDL, in which ``the conceptualization, design, conduct and evaluation of a learning project are directed by the learner''~\citep{brookfield2009:sdl}, is closely related; \citet{robinson2020:sdl} stress that learners new to it need appropriately scaffolded structure.

\emph{What we did.} From the initial design, assessment was a small research project rather than an exam. Students were free to choose the topic, as long as it related to the content presented. This freedom meant that some students could use the project to advance their own thesis research, while others could explore a new research question, or write a literature review to deepen their knowledge of a particular topic. The compulsory early abstract was our scaffold: it pushed students to think about the project and reflect on their questions of interest in advance, rather than leaving these decisions to the last minute. In Cycle 2, reports had to be written as a short research article in letter format, and some students worked with a state-of-the-art Earth system model under the co-supervision of an external expert (Section~\ref{Sec3.4}).

\emph{Evidence.} The project outputs went beyond what we had expected from what was conceived as a short introductory module. In 2020, 21 students produced 18 projects, ranging from analytical work, such as the stability analysis of an ocean box model, to numerical studies with regional and global models and literature reviews. Some projects became part of the students' theses, some became peer-reviewed publications~\citep[e.g.][]{birocchi2022:restime}, and their work was presented, in English, to an international audience at the \emph{I Early Career Symposium on Marine Biogeochemical Modelling}, in seven talks on projects by nine students (Section~\ref{Sec4.4}). The projects also served different purposes for different students: developing a thesis chapter or research question, learning a new skill such as using and modifying complex computational models, or simply having a first modelling experience. Similar outcomes were reported for other research-led online initiatives during the lockdown, such as the Bristol CMIP6 Data Hackathon~\citep{mitchell2022:hackathon}, which led to collaborative research outputs published in high-profile journals~\citep{wilson2022:BCPcmip6}.

\emph{What transfers, and caveats.} We believe that PGR modules should go beyond the study of existing literature and actively engage students in the research process, and that a free-choice research project is a natural way to do so with a mixed cohort. Its success depends on scaffolding (e.g. the early abstract, examples of good projects), adequate infrastructure and support (e.g. students could discuss their ideas with the lecturer and guest lecturers), freedom and independence to choose, and on enough time after the end of the taught element, which the 2021 format provided.

\subsection{P3: Make the mathematics visible and paced}
\label{Sec4.3}

\emph{Rationale.} Threshold concepts are ``akin to a portal, opening up a new and previously inaccessible way of thinking about something''; they are transformative, probably irreversible and integrative, and often troublesome~\citep{meyer2003:threshold}. \citet{pettersson2011:threshold} argues that the framework is useful in university mathematics education, where it had until then been little used. For many of our students, modelling itself---translating a biogeochemical question into a system of equations and back---was such a threshold, as were, for some, the ODEs and programming that we recommended but did not require. The way that teachers talk while doing mathematics also matters: \citet{planas2023:mathstalk} discuss what mathematics teaching talk is for, and \citet{sharpe2008:teachertalk}, in a study of secondary-school History lessons, identifies talk strategies, such as cued elicitation and recasting, through which teachers apprentice students into a discipline. The literature on teacher talking time, mostly from language teaching, argues that teachers should talk less and students more~\citep{kostadinovska2019:ttt,balbuena2022:ttt}; mathematics, with its ``chalk and talk'' tradition, makes this harder. Finally, active learning, defined as anything that ``involves students in doing things and thinking about the things they are doing''~\citep{bonwell1991:active}, has been shown in a meta-analysis of 225 studies to improve examination performance in STEM, with students in traditional lectures 1.5 times more likely to fail~\citep{freeman2014:active}.

\emph{What we did.} Our approach to the mathematical and computational modelling in this context was inspired by \citet{sarmiento2006:BGCbook}, who focus on teaching ``how we know than on what, thereby introducing (...) the tools with which they can add to our knowledge''. In practice, we introduced the fundamentals of marine biogeochemistry through modelling exercises, ``mathematising the context''~\citep{dunn2019:modellingframework}: formulating and addressing basic questions with simple box models, and building on these to more general frameworks and complex models. The pandemic changed how the derivations were taught. With no blackboard, derivations were first written in full on the slides, which made them run fast. Once the writing pad was available, the lecturer instead left a blank slide between steps and derived the equations live with the students, as on a blackboard. 
In Cycle 2, the longer format allowed more depth, exercise sheets and computational materials. To increase student engagement and assimilation of novel content, we also introduced short in-class exercises, in which students were divided into breakout rooms and given 5 minutes to work on a question relevant to the lecture. 
This was in line with studies such as \citet{cronhjort2018:engagement}, who found higher engagement and learning gains in a calculus course when traditional lectures were replaced by a flipped-classroom approach.

\emph{Evidence.} The clearest evidence comes from the 2020 survey, which was answered before the writing pad was used. Some students explicitly asked for more time on the equations, noting that some derivations were not simple and were developed too fast, and that on a ``traditional'' writing board the pace is naturally slower, which helps to assimilate the content; 5 of the 23 respondents found the lectures quick or very quick. The slower, live derivations were well received, and the request for exercises led to the exercise sheets of Cycle 2. As for prerequisites, the lecturers did not observe the lack of programming or ODE background as a real barrier. Programming was not required (some projects were literature reviews), and when one student met serious technical difficulties in running a global ocean biogeochemical model on a laptop, peers with computing expertise helped to solve the problem without the lecturer being asked. Because the survey did not record disciplines, we cannot compare experiences across backgrounds.

\emph{What transfers, and caveats.} Slides make it easy to show too much mathematics too fast. Writing derivations live, and talking through them with the students,  as well as introducing and breaking new content into questions, slows the lecturer down to the pace at which students can follow, and turns a monologue into a dialogue. Treating modelling, ODEs and programming as threshold concepts and skills suggests supporting them explicitly, rather than simply assuming them as prerequisites.

\subsection{P4: Open up the community}
\label{Sec4.4}

\emph{Rationale.} \citet{lave1991:situated} describe learning as legitimate peripheral participation: newcomers move from the periphery towards full participation in the practices of a community. 
The concept of a community of practice (CoP) has evolved since, from the dimensions of mutual engagement, joint enterprise and shared repertoire~\citep{wenger1998:cop} to the later triad of domain, community and practice~\citep{li2009:cop}, and has been developed into a social theory of learning~\citep{farnsworth2016:cop}.
As mentioned in Section~\ref{Sec1}, for PGR students, the relevant community are the research communities of their field(s) and adjacent ones.
Using the CoP framework, \citet{naidoo2020:pgmaths} studied the experiences of 31 postgraduate mathematics education students in South Africa who learned through digital platforms during the pandemic. The students valued the online collaborative discussions and the sharing of resources, but needed training in the platforms and time to engage with the material before discussing it. 
Group work was also central to the PBL approach of \citet{tarmizi2012:pbl} (mentioned in Section~\ref{Sec4.2}), in which postgraduate students solved statistics problems in groups of three and presented their solutions to the class.

\emph{What we did.} The original syllabus did not include external or international lecturers. With the move to Zoom, and with most academics also working remotely, it became possible to invite them, and we did so according to the module's needs and the students' interests, rather than depending on who happened to be visiting USP (Section~\ref{Sec3.1}). In 2020, two guest lectures were added: one on nonlinear coupling between the components of a complex multiscale system~\citep{ramirez2017:multiscale}, by an applied mathematician and professor from IAG-USP; and one on the development and applications of the world-leading UK marine biogeochemistry model MEDUSA\footnote{MEDUSA: Model of Ecosystem Dynamics, nutrient Utilisation, Sequestration and Acidification.}~\citep{yool2013:medusa}, by its lead developer from the UK's National Oceanography Centre (in English). In 2021, five of the 18 lectures were given by guest lecturers. The module was also opened to students from any Brazilian institution, and group projects were encouraged. Group work was part of the lecturer's plan from the start, but it was not announced at first, as we wanted to see how engaged the students would be; in the 2020 survey, students themselves proposed it, arguing that the heterogeneous class lent itself to multidisciplinary group projects, and it was then announced. Groups were self-formed and supported through Zoom and the students' WhatsApp group and, from 2021, through Slack and in-class breakout rooms. Finally, each edition led to a symposium, in which selected students presented their projects alongside keynote talks by emerging and world-leading researchers. The first, held online on 13th--14th January 2021, had six keynote speakers, chosen to balance career stage and gender, and seven student talks on projects by nine students (details in \Supp{4}).

\emph{Evidence.} The guest lectures were well attended and generated many questions. Uptake of group work was limited in 2020: only 3 of the 18 projects were done in pairs, and all three pairs were students from the same USP institute. On reflection, the late announcement---at the end of the first week of a two-week module---left little time for students who had just met online to form groups, and the projects of external students were individual. Cross-institution groups formed in later editions, when group work was announced from the start and the semester-long format gave more time: of the three group projects in 2021, one joined students from different institutions, and in 2022 all five group projects did (Section~\ref{Sec3.5}). Peer support also emerged spontaneously, as in the computing example of Section~\ref{Sec4.3}. Collaboration between students from distant institutions would not generally have been feasible in person: a student from the Northeast of Brazil, for example, would have had to travel thousands of kilometres to S\~ao Paulo and stay there for the duration of the module, while keeping up with their own research, which only happens in specific circumstances, such as a planned exchange or visiting period. The module was also bilingual in practice: lectures, communication and the survey were in Portuguese, while all slides, one guest lecture in 2020, and some materials were in English, and some students chose to write their projects in English. This was possible because all students had some proficiency in English, and the symposium was held fully in English, including the students' talks. Students engaged verbally in English, and the Zoom chat box made this more inclusive: during guest lectures and at the symposium, students who were less confident in their spoken English, or who were shy or intimidated, could write their questions instead of asking them aloud. This is a simple resource that the virtual setting made available, and one that an in-person setting does not easily offer.

\emph{What transfers, and caveats.} Guest lectures chosen for a module's needs, and a cohort drawn from several institutions, widen the community in which students learn. Presenting their own research to that community, in its working language and alongside leading researchers, is in our reading a clear step from peripheral towards fuller participation in the sense of \citet{lave1991:situated}. Group work across institutions needs to be offered early and given time. Institutional questions remain: whether institutions allow external guest lecturers to contribute to their modules, and their own staff to guest-lecture elsewhere, on an ad hoc basis; and most importantly, whether external PGR students can freely enrol and attend lectures at other institutions (a feature of the free, public HE context of Brazil). The UK's MAGIC and TCC suggest that this works when arranged at institutional level in tuition-charging countries. Finally, English as a working language was not a barrier for our cohorts, but could be one in other settings; offering a written channel for questions, such as a chat box or similar, can lower it.

\subsection{P5: Choose the delivery mode for access}
\label{Sec4.5}

\emph{Rationale.} In a review of 18 studies on digital practices in student-centred higher education during and after the pandemic, \citet{otto2024:digitalscl} found that student-centred models such as PBL were generally considered strengths during the move online. They also note that on-campus sessions may strengthen the sense of community and unplanned social interaction, that online collaboration depends on adequate infrastructure and training, and that the binary distinction between exclusively online and exclusively face-to-face learning is increasingly being challenged. \citet{hua2024:blended} found that, in blended settings, both self-directed learning and course experience affect students' satisfaction through their learning approaches. \citet{naidoo2020:pgmaths} recommends that students be given time and materials to engage with online mathematics before interacting in the online community.

\emph{What we did.} After 2020, the module could have returned to an in-person or hybrid format; it remained online by choice. Three reasons drove this decision. First, access: in-person delivery would have been prohibitive for students from other institutions outside S\~ao Paulo city, who made up about a third of the 2020 cohort. Second, the evidence from the 2020 edition, in which the online format had made possible the guest lectures, the mixed cohort and the symposium. Third, the module's goals: its diversity and the collaborative research skills it aims to develop depend on a cohort from many institutions. We also judged that a hybrid format would risk creating a two-tier class, in which students attending in person would have a different experience from those online, and would be less likely to work with them. The semester-long format, with lectures spaced over six weeks, also suited the students' busy PGR schedule.

\emph{Evidence and trade-offs.} The online format lost the informal conversations before and after classes that in-person teaching allows. Students partly replaced them with their own WhatsApp group, Slack\footnote{Slack is a proprietary digital collaboration platform supporting organised group messaging, file sharing and communication through topic-specific channels. See \url{https://slack.com}.} and breakout-room discussions. Following the students' requests, slides were made available and summary videos recorded after each class. These could also be provided ahead of the class, in line with the recommendation of \citet{naidoo2020:pgmaths} to give students materials in advance.

\emph{What transfers, and caveats.} The choice of delivery mode should follow from who the module is for. For a specialised PGR module whose potential students are spread across a large country, online delivery widens access and enables collaboration; for a cohort on one campus, the balance may be different.

\section{Discussion}
\label{Sec5}

\subsection{The Covid-19 pandemic as a catalyst within a longer development}
\label{Sec5.1}

Put simply, the Covid-19 pandemic forced the module online in 2020 (Cycle 1), the 2021 edition extended what had worked (Cycle 2), and by 2022 the module had settled as a full postgraduate module with only punctual changes (Cycle 3). The pandemic was therefore the largest single challenge in this development, and the catalyst for several of its most distinctive features, but it was not its only driver: the student-centred intent (P1) and the research-led coursework (P2) were in the pre-pandemic plan; the condensed format, the move online and the late arrival of the writing pad shaped how they were first enacted; and the students' feedback also shaped the changes of Cycle 2 (see Table~\ref{table1}). Several features that were first adopted out of necessity or opportunity, such as online delivery, international guest lectures and a cohort drawn from many institutions, were kept by choice once the necessity had passed (Section~\ref{Sec4.5}). This is why we present the module as a continuous development, rather than as an emergency adaptation. Although our module remained fully online rather than blended, it can also be seen as part of a wider shift in higher education towards a `new normal', in which online and campus-based practices are increasingly combined~\citep{otto2024:digitalscl}.

\subsection{The module as a community of practice}
\label{Sec5.2}

Looking back across the three cycles, the module can also be read as a small community of practice in the sense of \citet{lave1991:situated}, which we did not plan as such (at least not in this pedagogical theory sense). In terms of the triad of domain, community and practice~\citep{li2009:cop}, the \emph{domain} is the mathematical and computational modelling of marine biogeochemistry; the \emph{community} is the cohort, drawn from several disciplines and institutions, together with the lecturers, the guest lecturers and, through the symposium, the wider early-career and research community of the field; and the \emph{practice} is modelling research itself, as carried out in the projects. Read in this way, a student's path through the module follows a trajectory from peripheral towards fuller participation: introducing themselves, their research and interests in lecture 0; learning the shared repertoire of models, methods and vocabulary in the lectures and exercises; contributing to that practice in their own project, written as a research letter (P2); presenting it to their peers in the seminar; and, for some, presenting it at the symposium alongside established and internationally-leading researchers (P4). Peer support, such as the computing help of Section~\ref{Sec4.3}, and the inclusion of students who attended without enrolling, are also characteristic of such communities. 

\subsection{Limits of the evidence}
\label{Sec5.3}

This is a reflective account of a single module by its lecturer and co-responsible academic and administrator, who are also the authors (Section~\ref{Sec2}), and this approach has clear limits. The cohorts were small and there is no comparison group. Most of the evidence is self-reported by the students or recalled by the lecturers. The survey data come from the 2020 edition, are anonymous and are reported in aggregate; surveys in later editions were used for module development and are reported here only in broad terms. As the 2020 survey did not record students' disciplines, differences between disciplinary groups cannot be assessed. The outputs we report, such as publications and symposium talks, reflect the students' own abilities and research environments as much as the module. 
Finally, the design principles were named retrospectively. 
What we can say, with these limits, is what we did, why, what the students told us, and what they produced.

\subsection{From evidence to practice}
\label{Sec5.4}

Much of what we did is consistent with well-established evidence that has been slow to reach university teaching. There has been evidence for active learning for decades~\citep{michael2006:active}. For instance, in a seminal paper by \citet{deslauriers2011:active} and co-authored by Physics Nobel Laureate Carl Wieman, the authors compared two large sections of a first-year undergraduate physics course over one week. One was given traditional lectures by an experienced, highly rated instructor; the other was taught with research-based active methods by an inexperienced one. Attendance and engagement were higher in the second section, whose students did more than twice as well in a test on the topics covered. 
More than a decade ago, the evidence reviewed in Section~\ref{Sec4.3} was already strong enough for \citet{freeman2014:active} to question whether traditional lectures should still be used as the control in education research. \citet{wieman2014:active} supported this view, noting that most undergraduate STEM courses were nevertheless still taught by lecture. 
Yet mathematics (both applied and pure) postgraduate modules, in our experience, are still mostly taught by top-down lecture. Why is that? Our contribution is not new evidence of effectiveness, but a worked example of how these ideas, and the CoP perspective, can be put into practice in a specialised PGR mathematics module, under real constraints, and developed over several years. Here we invite colleagues to reflect on their practice as well, offering the design principles from Section~\ref{Sec4} as a starting point for reflection.
 
\section{Conclusions}
\label{Sec6}

As the pandemic onset triggered a global lockdown in early 2020, educators all over the world had to switch to distance-learning format. In our case, this was the start of a development that continued over three editions, from creating the module and adapting it to distance learning, through its extension into a full-length module, to its consolidation as a working postgraduate module at a world-class PGR programme. Despite the difficulties and the initial increase in workload, there were several gains, some of them unexpected, and we kept them after the pandemic. The research-led coursework provided students with an opportunity to work with peers from different disciplines and locations, to produce original research, and to present their work to an international audience. These are experiences that would not generally have been feasible in our in-person setting, or that had not been considered previously. Linked to that is the idea that it is important to treat postgraduate-research modules as the noun itself suggests: research-led modules, not reading-only.

For colleagues designing a similar module, our experience can be summarised in the five principles of Section~\ref{Sec4}: start from the students, and keep listening; learn modelling by doing research; make the mathematics visible and paced; open up the community; and choose the delivery mode for access. Our experience also suggests that distance learning should not be viewed as just an `online' version of teaching but as a different, complementary format, and that an effective teaching strategy may benefit from aspects of both virtual and in-person settings. As many of our improvements came from the students, this experience also demonstrates the value of student feedback as a module-development resource, during the module and for future cohorts.

This article does not address the impact of distance learning on students' wellbeing and performance, which a single module without a comparison group cannot answer. Studies at undergraduate and school level report small or no losses in performance~\citep{gosh2022:climatechangelearningCOVID,hodds2021:AlevelCOVID}, with support from Maths Support Centres as one possible factor~\citep{lishchynska2021:OnlineIrelandCOVID,mullen2021:IrelandAustraliaCOVID}. At postgraduate (Masters) level, \citet{li2023:graduatecovid} found that the effect of the pandemic on performance in a mathematics programme could be minimal with the right delivery method. PGR students, being usually more mature and autonomous~\citep{nishe2017:mathresources}, may differ from undergraduates. A fuller discussion, and a note on the retention of PhD graduates in Brazil, are given in \Supp{5}. Further studies at PGR level, particularly of modelling modules, would be a valuable direction for future work.

\section*{Funding information}
The work of F.d.M.V. was supported by CNPq - Conselho Nacional de Desenvolvimento Cient\'ifico e
Tecnol\'ogico under the grant number 249770/2013-0. T.A. and INCLINE have the financial support from CNPq and Funda\c{c}\~ao de Amparo a Pesquisa de S\~ao Paulo (FAPESP).

\section*{Acknowledgements}

The authors would like to thank and dedicate this article to: all students in this inaugural 2020 cohort, as well as those from later cohorts, for their engagement, feedback and for contributing so actively to the success of this project; and to all colleagues that, throughout the years, have contributed to the module: Prof Pedro Leite da Silva Dias, Dr Andrew Yool, Dr Malin \"{O}dalen, Dr Jamie Wilson, Dr C. Gabriela Mayorga-Adame and Dr Helena Cachanhuk.
F.d.M.V. is also grateful to Dr Ros Duhs for guidance and support with the manuscript, Dr Mia Tackney for providing valuable feedback on previous versions of this manuscript, and to artist Ms Anastaciya Nikitina for kindly designing the symposium posters.

AI-assisted writing tools (Claude and Copilot) were used to improve the clarity, grammar, and readability of the manuscript. They were also used to help draft and edit parts of the text, search the literature and provide a slide version of Figure 1. The authors reviewed and edited all AI-assisted text and take full responsibility for the content of the manuscript.

For the purpose of open access, the authors have applied a Creative Commons attribution (CC BY) license to any author accepted manuscript version arising.


\section*{Biographical notes}

\noindent \textbf{Francisco de Melo Vir\'issimo} is a mathematician working in environmental sciences, and was the lecturer of this module. He is currently a Researcher at the London School of Economics and Political Science, UK, as part of their Grantham Research Institute on Climate Change and the Environment. He is also a visiting researcher at INCLINE at USP in Brazil. By the time of the development of this module, he was working as a Research Scientist for the UK's National Oceanography Centre. He holds a BSc in Pure Mathematics, an MSc in Applied Mathematics, both from USP, and a PhD in Mathematics from the University of Bath, UK. 
\newline

\noindent \textbf{T\'ercio Ambrizzi} is an atmospheric scientist and is the co-responsible for this module. He is a Full Professor at the IAG-USP, the General Coordinator of INCLINE, and the Director of the Institute of Energy and Environment (IEE) at USP. He has a PhD in Meteorology from the University of Reading, UK, and his research focuses on dynamic meteorology, climate change and Regional climate modelling. Prof Ambrizzi is a member of the Brazilian Academy of Sciences, and he has published over one hundred scientific papers in peer-reviewed journals, and over 20 book chapters. He has also supervised dozens of Masters and PhD students, and postdoctoral researchers.
\newline

\noindent \textbf{L\'ivia M\'arcia Mosso Dutra} is an atmospheric scientist, and provided administrative support to the development of this module. She is an Administrative Assistant at the IAG-USP, Brazil. She has a BSc and MSc in Meteorology from IAG-USP, and is a collaborating member of the Group of Climate Studies (GrEC) and the INCLINE, both at USP. Her experience and research areas include: dynamic and synoptic meteorology; tropical, subtropical and extratropical cyclones; transitioning systems; climate change; regional climate modeling; seasonal prediction; and weather forecasts.

\bibliographystyle{unsrtnat}
\bibliography{refs_original,refs_new}

@book{lave1991:situated,
  author    = {Lave, J. and Wenger, E.},
  title     = {Situated Learning: Legitimate Peripheral Participation},
  publisher = {Cambridge University Press},
  address   = {Cambridge},
  year      = {1991},
  doi       = {10.1017/CBO9780511815355}
}

@book{wenger1998:cop,
  author    = {Wenger, E.},
  title     = {Communities of Practice: Learning, Meaning, and Identity},
  publisher = {Cambridge University Press},
  address   = {New York},
  year      = {1998}
}

@article{li2009:cop,
  author  = {Li, L. C. and Grimshaw, J. M. and Nielsen, C. and Judd, M. and Coyte, P. C. and Graham, I. D.},
  title   = {Evolution of {W}enger's concept of community of practice},
  journal = {Implementation Science},
  volume  = {4},
  pages   = {11},
  year    = {2009},
  doi     = {10.1186/1748-5908-4-11}
}

@article{farnsworth2016:cop,
  author  = {Farnsworth, V. and Kleanthous, I. and Wenger-Trayner, E.},
  title   = {Communities of practice as a social theory of learning: a conversation with {E}tienne {W}enger},
  journal = {British Journal of Educational Studies},
  volume  = {64},
  number  = {2},
  pages   = {139--160},
  year    = {2016},
  doi     = {10.1080/00071005.2015.1133799}
}

@incollection{brookfield2009:sdl,
  author    = {Brookfield, S. D.},
  title     = {Self-directed learning},
  booktitle = {International Handbook of Education for the Changing World of Work},
  publisher = {Springer},
  address   = {Dordrecht},
  year      = {2009},
  doi       = {10.1007/978-1-4020-5281-1_172}
}

@article{robinson2020:sdl,
  author  = {Robinson, J. D. and Persky, A. M.},
  title   = {Developing self-directed learners},
  journal = {American Journal of Pharmaceutical Education},
  volume  = {84},
  number  = {3},
  pages   = {847512},
  year    = {2020},
  doi     = {10.5688/ajpe847512}
}

@article{sun2023:sdl,
  author  = {Sun, W. and Hong, J.-C. and Dong, Y. and Huang, Y. and Fu, Q.},
  title   = {Self-directed learning predicts online learning engagement in higher education mediated by perceived value of knowing learning goals},
  journal = {The Asia-Pacific Education Researcher},
  volume  = {32},
  pages   = {307--316},
  year    = {2023},
  doi     = {10.1007/s40299-022-00653-6}
}

@article{hua2024:blended,
  author  = {Hua, M. and Wang, L. and Li, J.},
  title   = {The impact of self-directed learning experience and course experience on learning satisfaction of university students in blended learning environments: the mediating role of deep and surface learning approach},
  journal = {Frontiers in Psychology},
  volume  = {14},
  pages   = {1278827},
  year    = {2024},
  doi     = {10.3389/fpsyg.2023.1278827}
}

@book{weimer2002:learner,
  author    = {Weimer, Maryellen},
  title     = {Learner-Centered Teaching: Five Key Changes to Practice},
  publisher = {Jossey-Bass},
  address   = {San Francisco, CA},
  year      = {2002}
}

@article{trinidad2020:scl,
  author  = {Trinidad, J. E.},
  title   = {Understanding student-centred learning in higher education: students' and teachers' perceptions, challenges, and cognitive gaps},
  journal   = {Journal of Further and Higher Education},
  volume    = {44},
  number    = {8},
  pages     = {1013--1023},
  year      = {2020},
  publisher = {Routledge},
  doi       = {10.1080/0309877X.2019.1636214},
  url       = {https://doi.org/10.1080/0309877X.2019.1636214}
}

@article{wright2011:scl,
  author  = {Wright, G. B.},
  title   = {Student-centered learning in higher education},
  journal = {International Journal of Teaching and Learning in Higher Education},
  volume  = {23},
  number  = {3},
  pages   = {92--97},
  year    = {2011}
}

@incollection{oneill2005:scl,
  author    = {O'Neill, G. and McMahon, T.},
  title     = {Student-centred learning: what does it mean for students and lecturers?},
  booktitle = {Emerging Issues in the Practice of University Learning and Teaching},
  editor    = {O'Neill, G. and Moore, S. and McMullin, B.},
  publisher = {AISHE},
  address   = {Dublin},
  year      = {2005}
}

@book{robinson2012:scmaths,
  editor    = {Robinson, C.},
  title     = {Student-centred Approaches in Mathematics: Case Studies of Innovative Practice},
  publisher = {Maths, Stats and OR Network / National HE STEM Programme},
  year      = {2012}
}

@techreport{bonwell1991:active,
  author      = {Bonwell, C. C. and Eison, J. A.},
  title       = {Active Learning: Creating Excitement in the Classroom},
  institution = {The George Washington University, School of Education and Human Development},
  address     = {Washington, DC},
  type        = {ASHE-ERIC Higher Education Report},
  number      = {1},
  year        = {1991}
}

@article{freeman2014:active,
  author  = {Freeman, S. and Eddy, S. L. and McDonough, M. and Smith, M. K. and Okoroafor, N. and Jordt, H. and Wenderoth, M. P.},
  title   = {Active learning increases student performance in science, engineering, and mathematics},
  journal = {Proceedings of the National Academy of Sciences},
  volume  = {111},
  number  = {23},
  pages   = {8410--8415},
  year    = {2014},
  doi     = {10.1073/pnas.1319030111}
}

@article{deslauriers2011:active,
  author  = {Deslauriers, L. and Schelew, E. and Wieman, C.},
  title   = {Improved learning in a large-enrollment physics class},
  journal = {Science},
  volume  = {332},
  number  = {6031},
  pages   = {862--864},
  year    = {2011},
  doi     = {10.1126/science.1201783}
}

@article{wieman2014:active,
  author  = {Wieman, C. E.},
  title   = {Large-scale comparison of science teaching methods sends clear message},
  journal = {Proceedings of the National Academy of Sciences},
  volume  = {111},
  number  = {23},
  pages   = {8319--8320},
  year    = {2014},
  doi     = {10.1073/pnas.1407304111}
}

@article{michael2006:active,
  author  = {Michael, J.},
  title   = {Where's the evidence that active learning works?},
  journal = {Advances in Physiology Education},
  volume  = {30},
  pages   = {159--167},
  year    = {2006},
  doi     = {10.1152/advan.00053.2006}
}

@article{kostadinovska2019:ttt,
  author  = {Kostadinovska-Stojchevska, B. and Popovikj, I.},
  title   = {Teacher talking time vs. student talking time: moving from teacher-centered classroom to learner-centered classroom},
  journal = {International Journal of Applied Language and Cultural Studies},
  volume  = {2},
  number  = {2},
  year    = {2019},
  doi     = {10.34301/alsc.v2i2.22}
}

@article{balbuena2022:ttt,
  author  = {Balbuena Ortega, M. P. and Cucurachi Moctezuma, J.},
  title   = {Teachers' awareness regarding teacher talking time ({TTT}) and the necessary techniques to regulate it},
  journal = {International Journal of Humanities and Social Science},
  volume  = {12},
  number  = {1},
  year    = {2022},
  doi     = {10.30845/ijhss.v12n1p3}
}

@article{planas2023:mathstalk,
  author  = {Planas, N. and Adler, J. and Mwadzaangati, L.},
  title   = {What is mathematics teaching talk for? {A} response based on three sites of practice in mathematics education},
  journal = {ZDM -- Mathematics Education},
  volume  = {55},
  pages   = {521--534},
  year    = {2023},
  doi     = {10.1007/s11858-022-01452-5}
}

@article{sharpe2008:teachertalk,
    title = {How can teacher talk support learning?},
    journal = {Linguistics and Education},
    volume = {19},
    number = {2},
    pages = {132-148},
    year = {2008},
    issn = {0898-5898},
    doi = {https://doi.org/10.1016/j.linged.2008.05.001},
    url = {https://www.sciencedirect.com/science/article/pii/S0898589808000260},
    author = {Tina Sharpe}
}

@incollection{meyer2003:threshold,
  author    = {Meyer, J. H. F. and Land, R.},
  title     = {Threshold concepts and troublesome knowledge: linkages to ways of thinking and practising within the disciplines},
  booktitle = {Improving Student Learning -- Ten Years On},
  editor    = {Rust, C.},
  publisher = {OCSLD},
  address   = {Oxford},
  year      = {2003}
}

@inproceedings{pettersson2011:threshold,
  author    = {Pettersson, K.},
  title     = {Threshold concepts: a framework for research in university mathematics education},
  publisher = {University of Rzesz\'ow},
  booktitle = {Proceedings of the Seventh Congress of the European Society for Research in Mathematics Education ({CERME} 7)},
  year      = {2011},
  editor    = {Pytlak, Marta and Rowland, Tim and Swoboda, Ewa},
  pages     = {2063--2072},
  isnb      = {978-83-7338-683-9}
}

@article{tarmizi2010:pbl,
  author  = {Tarmizi, R. A. and Bayat, S.},
  title   = {Effects of problem-based learning approach in learning of statistics among university students},
  journal = {Procedia -- Social and Behavioral Sciences},
  volume  = {8},
  pages   = {384--392},
  year    = {2010},
  doi     = {10.1016/j.sbspro.2010.12.054}
}

@article{tarmizi2012:pbl,
  author  = {Tarmizi, R. A. and Bayat, S.},
  title   = {Collaborative problem-based learning in mathematics: a cognitive load perspective},
  journal = {Procedia -- Social and Behavioral Sciences},
  volume  = {32},
  pages   = {344--350},
  year    = {2012},
  doi     = {10.1016/j.sbspro.2012.01.051}
}

@article{rezio2022:pbl,
  author  = {R\'ezio, S. and Andrade, M. P. and Teodoro, M. F.},
  title   = {Problem-based learning and applied mathematics},
  journal = {Mathematics},
  volume  = {10},
  number  = {16},
  pages   = {2862},
  year    = {2022},
  doi     = {10.3390/math10162862},
  url     = {https://doi.org/10.3390/math10162862}
}

@article{otto2024:digitalscl,
  author  = {Otto, S. and Bertel, L. B. and Lyngdorf, N. E. R. and Markman, A. O. and Andersen, T. and Ryberg, T.},
  title   = {Emerging digital practices supporting student-centered learning environments in higher education: a review of literature and lessons learned from the {C}ovid-19 pandemic},
  journal = {Education and Information Technologies},
  volume  = {29},
  pages   = {1673--1696},
  year    = {2024},
  doi     = {10.1007/s10639-023-11789-3}
}

@article{naidoo2020:pgmaths,
  author  = {Naidoo, J.},
  title   = {Postgraduate mathematics education students' experiences of using digital platforms for learning within the {COVID}-19 pandemic era},
  journal = {Pythagoras},
  volume  = {41},
  number  = {1},
  pages   = {a568},
  year    = {2020},
  doi     = {10.4102/pythagoras.v41i1.568}
}

@book{schon1983:reflective,
  author    = {Sch\"on, D. A.},
  title     = {The Reflective Practitioner: How Professionals Think in Action},
  publisher = {Routledge},
  year      = {2017},
  isbn      = {9781315237473},
  doi       = {10.4324/9781315237473},
  url       = {https://doi.org/10.4324/9781315237473}
}

@article{dbrc2003:dbr,
  author  = {{Design-Based Research Collective}},
  title   = {Design-based research: an emerging paradigm for educational inquiry},
  journal   = {Educational Researcher},
  volume    = {32},
  number    = {1},
  pages     = {5--8},
  year      = {2003},
  doi       = {10.3102/0013189X032001005},
  url       = {https://doi.org/10.3102/0013189X032001005}
}

@article{saito2013:interdisciplinary,
  author  = {Saito, Laurel and Link, Timothy E. and Fernald, Alexander and Kohne, Lisa},
  title   = {Lessons learned from an inter-institutional graduate course on interdisciplinary modeling for water-related issues and changing climate},
  journal = {Journal of Contemporary Water Research \& Education},
  volume  = {152}, number = {1}, pages = {4--13}, year = {2013},
  doi     = {10.1111/j.1936-704X.2013.03161.x}
}

@article{cortez2023:stochastic,
  author  = {Cortez, Mark Jayson and Akil, Alan Eric and Josi\'c, Kre\v{s}imir and Stewart, Alexander J.},
  title   = {Incorporating computational challenges into a multidisciplinary course on stochastic processes},
  journal = {SIAM Review},
  volume  = {65}, number = {4}, pages = {1152--1170}, year = {2023},
  doi     = {10.1137/21M1445545}
}

@article{li2023:graduatecovid,
  author  = {Li, Kuiyuan and Liu, Jia},
  title   = {Impacts of {COVID-19} on a mathematics graduate programme},
  journal   = {International Journal of Mathematical Education in Science and Technology},
  volume    = {54},
  number    = {5},
  pages     = {767--781},
  year      = {2023},
  publisher = {Taylor \& Francis},
  doi       = {10.1080/0020739X.2021.1966849},
  url       = {https://doi.org/10.1080/0020739X.2021.1966849}
}

@article{vansebille2018:lagrangian,
title = {Lagrangian ocean analysis: Fundamentals and practices},
journal = {Ocean Modelling},
volume = {121},
pages = {49-75},
year = {2018},
issn = {1463-5003},
doi = {https://doi.org/10.1016/j.ocemod.2017.11.008},
url = {https://www.sciencedirect.com/science/article/pii/S1463500317301853},
author = {Erik {van Sebille} and Stephen M. Griffies and Ryan Abernathey and Thomas P. Adams and Pavel Berloff and Arne Biastoch and Bruno Blanke and Eric P. Chassignet and Yu Cheng and Colin J. Cotter and Eric Deleersnijder and Kristofer Döös and Henri F. Drake and Sybren Drijfhout and Stefan F. Gary and Arnold W. Heemink and Joakim Kjellsson and Inga Monika Koszalka and Michael Lange and Camille Lique and Graeme A. MacGilchrist and Robert Marsh and C. Gabriela {Mayorga Adame} and Ronan McAdam and Francesco Nencioli and Claire B. Paris and Matthew D. Piggott and Jeff A. Polton and Siren Rühs and Syed H.A.M. Shah and Matthew D. Thomas and Jinbo Wang and Phillip J. Wolfram and Laure Zanna and Jan D. Zika}
}

@article{wilson2018:paleo,
author = {Wilson, J. D. and Monteiro, F. M. and Schmidt, D. N. and Ward, B. A. and Ridgwell, A.},
title = {Linking Marine Plankton Ecosystems and Climate: A New Modeling Approach to the Warm Early {Eocene} Climate},
journal = {Paleoceanography and Paleoclimatology},
volume = {33},
number = {12},
pages = {1439-1452},
doi = {https://doi.org/10.1029/2018PA003374},
url = {https://agupubs.onlinelibrary.wiley.com/doi/abs/10.1029/2018PA003374},
eprint = {https://agupubs.onlinelibrary.wiley.com/doi/pdf/10.1029/2018PA003374},
year = {2018}
}

@Article{odalen2020:paleo,
AUTHOR = {\"Odalen, M. and Nycander, J. and Ridgwell, A. and Oliver, K. I. C. and Peterson, C. D. and Nilsson, J.},
TITLE = {Variable {C/P} composition of organic production and its effect on ocean carbon storage in glacial-like model simulations},
JOURNAL = {Biogeosciences},
VOLUME = {17},
YEAR = {2020},
NUMBER = {8},
PAGES = {2219--2244},
URL = {https://bg.copernicus.org/articles/17/2219/2020/},
DOI = {10.5194/bg-17-2219-2020}
}

@Article{eyring2016:CMIP6,
AUTHOR = {Eyring, V. and Bony, S. and Meehl, G. A. and Senior, C. A. and Stevens, B. and Stouffer, R. J. and Taylor, K. E.},
TITLE = {{Overview of the Coupled Model Intercomparison Project Phase 6 (CMIP6)
experimental design and organization}},
JOURNAL = {Geoscientific Model Development},
VOLUME = {9},
YEAR = {2016},
NUMBER = {5},
PAGES = {1937--1958},
URL = {https://gmd.copernicus.org/articles/9/1937/2016/},
DOI = {10.5194/gmd-9-1937-2016}
}

@article {ramirez2017:multiscale,
      author = "Enver Ramirez and Pedro L. da Silva Dias and Carlos F. M. Raupp",
      title = "Multiscale Atmosphere–Ocean Interactions and the Low-Frequency Variability in the Equatorial Region",
      journal = "Journal of the Atmospheric Sciences",
      year = "2017",
      publisher = "American Meteorological Society",
      address = "Boston MA, USA",
      volume = "74",
      number = "8",
      doi = "10.1175/JAS-D-15-0325.1",
      pages=      "2503 - 2523",
      url = "https://journals.ametsoc.org/view/journals/atsc/74/8/jas-d-15-0325.1.xml"
}

@article{dmv2024:seasonality,
author = {de Melo Viríssimo, Francisco and Martin, Adrian P. and Henson, Stephanie A. and Wilson, Jamie D.},
title = {Seasonality in Carbon Flux Attenuation Explains Spatial Variability in Transfer Efficiency},
journal = {Geophysical Research Letters},
volume = {51},
number = {4},
pages = {e2023GL107050},
doi = {https://doi.org/10.1029/2023GL107050},
url = {https://agupubs.onlinelibrary.wiley.com/doi/abs/10.1029/2023GL107050},
eprint = {https://agupubs.onlinelibrary.wiley.com/doi/pdf/10.1029/2023GL107050},
note = {e2023GL107050 2023GL107050},
year = {2024}
}

@incollection {birocchi2022:restime,
    AUTHOR = {Birocchi, Paula and Ferreira, Juliana Correa Neiva and Dottori, Marcelo},
     TITLE = {Estimating the Residence Time in Estuaries: Methods and Application},
 BOOKTITLE = {Challenges in Estuarine and Coastal Science},
 PUBLISHER = {Pelagic Publishing},
   ADDRESS = {United Kingdom},
    SERIES = {Estuarine and Coastal Sciences Association 50th Anniversary Volume},
      YEAR = {2022},
     PAGES = {59--70},
       DOI = {10.53061/GAYD3051},
       URL = {https://doi.org/10.53061/GAYD3051}
}

@article{gillard2021:specialissueINTROCOVID,
    author = {Gillard, Jonathan and Ketnor, Claire and Mac an Bhaird, Ciarán and Smith, Cathy},
    title = "{Special issue editorial: restarting the new normal}",
    journal = {Teaching Mathematics and its Applications: An International Journal of the IMA},
    volume = {40},
    number = {4},
    pages = {249-253},
    year = {2021},
    month = {11},
    issn = {0268-3679},
    doi = {10.1093/teamat/hrab026},
    url = {https://doi.org/10.1093/teamat/hrab026},
    eprint = {https://academic.oup.com/teamat/article-pdf/40/4/249/42370565/hrab026.pdf},
}

@article{hilliam2021:openuniCOVID,
    author = {Hilliam, Rachel and Goldrei, Derek and Arrowsmith, Gaynor and Siddons, Alexander and Brown, Cath},
    title = "{Mathematics and statistics distance learning: more than just online teaching}",
    journal = {Teaching Mathematics and its Applications: An International Journal of the IMA},
    volume = {40},
    number = {4},
    pages = {374-391},
    year = {2021},
    month = {09},
    issn = {0268-3679},
    doi = {10.1093/teamat/hrab012},
    url = {https://doi.org/10.1093/teamat/hrab012},
    eprint = {https://academic.oup.com/teamat/article-pdf/40/4/374/42370588/hrab012.pdf},
}

@article{nifhloinn2021:softwareCOVID,
    author = {Ní Fhloinn, Eabhnat and Fitzmaurice, Olivia},
    title = "{How and why? Technology and practices used by university mathematics lecturers for emergency remote teaching during the COVID-19 pandemic}",
    journal = {Teaching Mathematics and its Applications: An International Journal of the IMA},
    volume = {40},
    number = {4},
    pages = {392-416},
    year = {2021},
    month = {10},
    issn = {0268-3679},
    doi = {10.1093/teamat/hrab018},
    url = {https://doi.org/10.1093/teamat/hrab018},
    eprint = {https://academic.oup.com/teamat/article-pdf/40/4/392/42370593/hrab018.pdf},
}

@article{hodds2021:AlevelCOVID,
    author = {Hodds, Mark},
    title = "{The early impact of the COVID-19 pandemic on mathematical competencies on entry into a UK university}",
    journal = {Teaching Mathematics and its Applications: An International Journal of the IMA},
    volume = {40},
    number = {4},
    pages = {254-262},
    year = {2021},
    month = {10},
    issn = {0268-3679},
    doi = {10.1093/teamat/hrab021},
    url = {https://doi.org/10.1093/teamat/hrab021},
    eprint = {https://academic.oup.com/teamat/article-pdf/40/4/254/42370536/hrab021.pdf},
}

@article{mullen2021:IrelandAustraliaCOVID,
    author = {Mullen, Claire and Pettigrew, Jim and Cronin, Anthony and Rylands, Leanne and Shearman, Donald},
    title = "{Mathematics is different: student and tutor perspectives from Ireland and Australia on online support during COVID-19}",
    journal = {Teaching Mathematics and its Applications: An International Journal of the IMA},
    volume = {40},
    number = {4},
    pages = {332-355},
    year = {2021},
    month = {09},
    issn = {0268-3679},
    doi = {10.1093/teamat/hrab014},
    url = {https://doi.org/10.1093/teamat/hrab014},
    eprint = {https://academic.oup.com/teamat/article-pdf/40/4/332/42370579/hrab014.pdf},
}

@article{lishchynska2021:OnlineIrelandCOVID,
    author = {Lishchynska, Maryna and Palmer, Catherine and Cregan, Vincent},
    title = "{Online mathematics supports in lieu of university tutorials during COVID-19: student and lecturer perspectives}",
    journal = {Teaching Mathematics and its Applications: An International Journal of the IMA},
    volume = {40},
    number = {4},
    pages = {417-435},
    year = {2021},
    month = {09},
    issn = {0268-3679},
    doi = {10.1093/teamat/hrab015},
    url = {https://doi.org/10.1093/teamat/hrab015},
    eprint = {https://academic.oup.com/teamat/article-pdf/40/4/417/42370583/hrab015.pdf},
}

@article{gosh2022:climatechangelearningCOVID,
    doi = {10.1038/s43247-022-00506-6},
    author = {Ghosh, S. and Pulford, S. and Bloom, A.J.},
    journal = {Commun Earth Environ},
    title = {Remote learning slightly decreased student performance in an introductory undergraduate course on climate change},
    year = {2022},
    volume = {3},
    url = {https://doi.org/10.1038/s43247-022-00506-6},
    pages = {177},
}

@article{dunn2019:modellingframework,
    author = {Dunn, Peter K and Marshman, Margaret F},
    title = "{Teaching mathematical modelling: a framework to support teachers’ choice of resources}",
    journal = {Teaching Mathematics and its Applications: An International Journal of the IMA},
    volume = {39},
    number = {2},
    pages = {127-144},
    year = {2020},
    issn = {0268-3679},
    doi = {10.1093/teamat/hrz008},
    url = {https://doi.org/10.1093/teamat/hrz008},
    eprint = {https://academic.oup.com/teamat/article-pdf/39/2/127/33325726/hrz008.pdf},
}

@Article{veiga2019:besm,
AUTHOR = {Veiga, S. F. and Nobre, P. and Giarolla, E. and Capistrano, V. and Baptista Jr., M. and Marquez, A. L. and Figueroa, S. N. and Bonatti, J. P. and Kubota, P. and Nobre, C. A.},
TITLE = {{The Brazilian Earth System Model ocean-atmosphere (BESM-OA) version 2.5: evaluation of its CMIP5 historical simulation}},
JOURNAL = {Geoscientific Model Development},
VOLUME = {12},
YEAR = {2019},
NUMBER = {4},
PAGES = {1613--1642},
URL = {https://gmd.copernicus.org/articles/12/1613/2019/},
DOI = {10.5194/gmd-12-1613-2019}
}

@article{cucinotta2020:covid, 
title={{WHO Declares COVID-19 a Pandemic}}, 
volume={91}, url={https://www.mattioli1885journals.com/index.php/actabiomedica/article/view/9397}, DOI={10.23750/abm.v91i1.9397},
number={1}, 
journal={Acta Biomedica Atenei Parmensis}, 
author={Cucinotta, Domenico and Vanelli, Maurizio}, 
year={2020}, 
month={Mar.}, 
pages={157–160} 
}

@article{cronhjort2018:engagement,
    author = {Cronhjort, Mikael and Filipsson, Lars and Weurlander, Maria},
    title = "{Improved engagement and learning in flipped-classroom calculus}",
    journal = {Teaching Mathematics and its Applications: An International Journal of the IMA},
    volume = {37},
    number = {3},
    pages = {113-121},
    year = {2018},
    month = {05},
    issn = {0268-3679},
    doi = {10.1093/teamat/hrx007},
    url = {https://doi.org/10.1093/teamat/hrx007},
    eprint = {https://academic.oup.com/teamat/article-pdf/37/3/113/25692120/hrx007.pdf},
}

@article{nishe2017:mathresources,
    author = {Ní Shé, Caitríona and Mac an Bhaird, Ciarán and Ní Fhloinn, Eabhnat and O’Shea, Ann},
    title = "{Students’ and lecturers’ views on mathematics resources}",
    journal = {Teaching Mathematics and its Applications: An International Journal of the IMA},
    volume = {36},
    number = {4},
    pages = {183-199},
    year = {2017},
    month = {02},
    issn = {0268-3679},
    doi = {10.1093/teamat/hrw026},
    url = {https://doi.org/10.1093/teamat/hrw026},
    eprint = {https://academic.oup.com/teamat/article-pdf/36/4/183/21967113/hrw026.pdf},
}

@inproceedings{florensa2016:mathmodelling,
  TITLE = {{SRP design in an Elasticity course: the role of mathematic modelling}},
  AUTHOR = {Florensa, Ignasi and Bosch, Marianna and Gasc{\'o}n, Josep and Mata, Marta},
  URL = {https://hal.science/hal-01337877},
  BOOKTITLE = {{First conference of International Network for Didactic Research in University Mathematics}},
  ADDRESS = {Montpellier, France},
  HAL_LOCAL_REFERENCE = {TWG2: Modelling and mathematics in other disciplines},
  YEAR = {2016},
  MONTH = Mar,
  PUBLISHER= {},
  HAL_ID = {hal-01337877},
  HAL_VERSION = {v1},
}

@article{sokolowski2015:mathmodelling,
    doi = {10.22492/ije.3.1.06},
    author = {Sokolowski, A.},
    journal = {{IAFOR Journal of Education}},
    title = {The Effects of Mathematical Modelling on Students’ Achievement-Meta-Analysis of Research},
    year = {2015},
    month = {2},
    volume = {3},
    url = {https://doi.org/10.22492/ije.3.1.06},
    pages = {93-114},
    number = {1},
}

@Article{yool2013:medusa,
AUTHOR = {Yool, A. and Popova, E. E. and Anderson, T. R.},
TITLE = {{MEDUSA-2.0: an intermediate complexity biogeochemical model  of the marine carbon cycle for climate change and ocean acidification studies}},
JOURNAL = {Geoscientific Model Development},
VOLUME = {6},
YEAR = {2013},
NUMBER = {5},
PAGES = {1767--1811},
URL = {https://gmd.copernicus.org/articles/6/1767/2013/},
DOI = {10.5194/gmd-6-1767-2013}
}

@Article{ridgwell2007:cgenie,
AUTHOR = {Ridgwell, A. and Hargreaves, J. C. and Edwards, N. R. and Annan, J. D. and Lenton, T. M. and Marsh, R. and Yool, A. and Watson, A.},
TITLE = {{Marine geochemical data assimilation in an efficient Earth System Model of global biogeochemical cycling}},
JOURNAL = {Biogeosciences},
VOLUME = {4},
YEAR = {2007},
NUMBER = {1},
PAGES = {87--104},
URL = {https://bg.copernicus.org/articles/4/87/2007/},
DOI = {10.5194/bg-4-87-2007}
}

@article{wilson2022:BCPcmip6,
author = {Jamie D. Wilson  and Oliver Andrews  and Anna Katavouta  and Francisco de Melo Viríssimo  and Ros M. Death  and Markus Adloff  and Chelsey A. Baker  and Benedict Blackledge  and Fraser W. Goldsworth  and Alan T. Kennedy-Asser  and Qian Liu  and Katie R. Sieradzan  and Emily Vosper  and Rui Ying },
title = {{The biological carbon pump in CMIP6 models: 21st century trends and uncertainties}},
journal = {Proceedings of the National Academy of Sciences},
volume = {119},
number = {29},
pages = {e2204369119},
year = {2022},
doi = {10.1073/pnas.2204369119},
URL = {https://www.pnas.org/doi/abs/10.1073/pnas.2204369119},
eprint = {https://www.pnas.org/doi/pdf/10.1073/pnas.2204369119}
}

@article{mitchell2022:hackathon,
author = {Mitchell, Dann M. and Stone, Emma J. and Andrews, Oliver D. and Bamber, Jonathan L. and Bingham, Rory J. and Browse, Jo and Henry, Matthew and MacLeod, David M. and Morten, Joanne M. and Sauter, Christoph A. and Smith, Christopher J. and Thomas, James and Thomson, Stephen I. and Wilson, Jamie D. and the Bristol CMIP6 Data Hackathon Participants},
title = {{The Bristol CMIP6 Data Hackathon}},
journal = {Weather},
volume = {77},
number = {6},
pages = {218-221},
doi = {https://doi.org/10.1002/wea.4161},
url = {https://rmets.onlinelibrary.wiley.com/doi/abs/10.1002/wea.4161},
eprint = {https://rmets.onlinelibrary.wiley.com/doi/pdf/10.1002/wea.4161},
year = {2022}
}

@article{dmv2022:seasonality,
author = {de Melo Viríssimo, Francisco and Martin, Adrian P. and Henson, Stephanie A.},
title = {Influence of Seasonal Variability in Flux Attenuation on Global Organic Carbon Fluxes and Nutrient Distributions},
journal = {Global Biogeochemical Cycles},
volume = {36},
number = {2},
pages = {e2021GB007101},
doi = {https://doi.org/10.1029/2021GB007101},
url = {https://agupubs.onlinelibrary.wiley.com/doi/abs/10.1029/2021GB007101},
eprint = {https://agupubs.onlinelibrary.wiley.com/doi/pdf/10.1029/2021GB007101},
note = {e2021GB007101 2021GB007101},
year = {2022}
}

@book{sarmiento2006:BGCbook,
 ISBN = {9780691017075},
 URL = {http://www.jstor.org/stable/j.ctt3fgxqx},
 author = {Jorge L. Sarmiento and Nicolas Gruber},
 publisher = {Princeton University Press},
 address = {Princeton, New Jersey},
 title = {Ocean Biogeochemical Dynamics},
 urldate = {2023-04-13},
 year = {2006}
}

\end{document}